\documentclass[12pt]{amsart}
\usepackage{amsmath,amssymb,amsthm,mathtools}
\usepackage[a4paper,margin=25mm]{geometry}
\usepackage{microtype,booktabs,array,mathrsfs,bm}
\usepackage[colorlinks=true,urlcolor=blue]{hyperref}
\newtheorem{theorem}{Theorem}[section]
\newtheorem{proposition}[theorem]{Proposition}
\newtheorem{lemma}[theorem]{Lemma}
\newtheorem{corollary}[theorem]{Corollary}

\theoremstyle{remark}\newtheorem{remark}[theorem]{Remark}
\newcommand{\F}{\mathbb F}
\newcommand{\Tr}{\operatorname{Tr}}

\newcommand{\GL}{\operatorname{GL}}
\newcommand{\Sp}{\operatorname{Sp}}

\numberwithin{equation}{section}
\allowdisplaybreaks
\theoremstyle{definition}
\newcommand{\Q}{\mathbb Q}
\newcommand{\C}{\mathbb C}
\newcommand{\SO}{\operatorname{SO}}
\newcommand{\OO}{\operatorname{O}}
\newcommand{\UU}{\operatorname{U}}
\newcommand{\Ind}{\operatorname{Ind}}

\newcommand{\End}{\operatorname{End}}

\newcommand{\Fix}{\operatorname{Fix}}
\newcommand{\Lag}{\operatorname{Lag}}
\newcommand{\gbinom}[3]{\genfrac{[}{]}{0pt}{}{#1}{#2}_{#3}}
\newcommand{\gb}[2]{\gbinom{#1}{#2}{Q}}

\theoremstyle{plain}
\title[Lagrangian intersection distributions]{Intersection distributions of semilinear symplectic maps\\
and a comparison with odd orthogonal groups}
\author{Tomoya Hayata}
\address[Tomoya Hayata]{Keio University School of Medicine,
4-1-1 Hiyoshi, Kohoku-ku, Yokohama, 223-8521, Japan}
\address[Tomoya Hayata]{RIKEN Center for Interdisciplinary Theoretical
and Mathematical Sciences (iTHEMS), RIKEN, Wako 351-0198, Japan}
\email{hayata@keio.jp}

\author{Takahiro Tsushima}
\address[Takahiro Tsushima]{Keio University School of Medicine,
4-1-1 Hiyoshi, Kohoku-ku, Yokohama, 223-8521, Japan}
\email{tsushima@keio.jp}

\makeatletter
\@ifundefined{subjclassname@2020}{%
  \@namedef{subjclassname@2020}{\textup{2020} Mathematics Subject Classification}%
}{}
\makeatother
\thanks{The first author was supported by JSPS KAKENHI Grant Number
JP24K00630 and JST COI-NEXT Grant Number JPMJPF2221.
The second author was supported by JSPS KAKENHI Grant Number JP25K06959.}
\begin{document}
\begin{abstract}
Let $K=\F_{P^H}$, where $P$ is a prime power, and let $T$ be an
invertible symplectic map semilinear with respect to $a\mapsto a^P$ on a
$2r$-dimensional symplectic space over $K$. Suppose that the
characteristic polynomial of $T^H$ is irreducible over $\F_P$ (it automatically belongs to $\F_P[Z]$ and is self-reciprocal).
We determine the number of $K$-rational Lagrangians $L$ for each
value of $\dim_K(L\cap TL)$. The formulas hold in every rank and
characteristic, are independent of the prescribed polynomial,
and depend on $H$ only through $Q=P^H$ and the parity of $H$.
The proof uses the Shintani character formula of Asai and Digne--Michel,
parabolic compression, and the distance algebra of the dual polar graph.
We extend the distance formula to every strongly regular semisimple
Shintani norm type and prove equality of the symplectic and split
odd orthogonal distributions for matching norm types in odd
characteristic at every extension degree. We also deduce exact twisted-walk
counts and, for odd $H$, a Bernoulli-sum displacement law for the
symplectic action. Finally, without the irreducibility
hypothesis, we characterize transverse Lagrangians admitting a
basis satisfying $\omega(v_i,Tv_j)=\delta_{ij}$ in terms of a
semilinear return map and a descended bilinear or Hermitian form.
\end{abstract}

\maketitle

\section{Introduction and main results}
Let $L$ be a Lagrangian in a $2r$-dimensional symplectic space over
a finite field. For an invertible semilinear symplectic map $T$,
the integer
\[
 d(L,TL)=r-\dim(L\cap TL)
\]
measures the displacement of $L$ in the dual polar graph.
Displacement zero means that $L$ is $T$-invariant, and displacement
$r$ means that $L$ and $TL$ are transverse. We determine the number
of Lagrangians at every displacement when the iterated linear map
$T^H$ has an irreducible self-reciprocal characteristic polynomial
over the fixed field.

The resulting distribution is uniform in the polynomial and holds
in all characteristics. Its dependence on the extension degree is
controlled by parity. The main argument passes from geometric
fixed-point counts to traces on the distance eigenspaces.
The phase-weighted Digne--Michel trace formula, combined with
parabolic compression and Lusztig's Fourier matrices, determines
these traces directly at each field size. The dependence on the
extension degree is governed by the Frobenius phases, which are
signs in split types $B$ and $C$. This parity mechanism is due to Asai \cite[Theorem~2.4.10]{Asai}; our contribution is the explicit distance distribution and the closed subset-polynomial evaluation for arbitrary strongly regular norm types.

We also compare the symplectic and split odd orthogonal distributions at every extension degree and derive spectral and probabilistic consequences.
Finally, we distinguish the count of transverse Lagrangians from the
additional conditions needed for normalized coefficient counts.

\subsection{The complete Lagrangian intersection distribution}
Let $p$ be prime, $P=p^e$ with $e\ge1$, and
\[
 k=\F_P,\qquad K=\F_Q,\qquad Q=P^H,\qquad F(a)=a^P,
 \qquad H,r\ge1.
\]
Let $(V,\omega)$ be a $2r$-dimensional symplectic space over $K$.
Suppose that $T:V\to V$ is an invertible $F$-semilinear map with
$\omega(Tv,Tw)=F(\omega(v,w))$, and that the $K$-linear map $T^H$
has a characteristic polynomial $G$ irreducible over $k$ (membership in $k[Z]$ and self-reciprocity are automatic, as shown in Section~\ref{g:sec:descent}).
The irreducibility condition is over $k$, not necessarily over $K$;
it makes the descended element regular elliptic.

For $0\le i\le r$, set
\[
 M_i(T)=\#\{L\in\Lag(V)(K):\dim_K(L\cap TL)=r-i\}.
\]
Thus $i$ is the distance from $L$ to $TL$ in the dual polar graph.
Our principal result, Theorem~\ref{g:thm:distribution}, is
$M_0(T)=0$ and, for $1\le i\le r$,
\begin{equation}\label{g:eq:intro-distribution}
 M_i(T)=
 \begin{cases}
 Q^{\binom i2}\gb{r-1}{i-1}(Q^r+1),&H\text{ odd},\\[2mm]
 Q^{\binom i2}\gb{r}{i}\bigl(Q^i-(-1)^i\bigr),&H\text{ even},
 \end{cases}
\end{equation}
where $\gb{a}{b}=\prod_{j=0}^{b-1}
(Q^{a-j}-1)/(Q^{b-j}-1)$ denotes a Gaussian binomial coefficient
(and $\gb{a}{0}=1$). These formulas apply for every $r,H$ and
in every defining characteristic, including characteristic two.
The coefficients of $G$ do not enter the formulas. The vanishing
$M_0(T)=0$ follows directly from Lang descent: a $T$-stable
Lagrangian would give an invariant $k$-rational Lagrangian for the
descended irreducible linear operator
(see the argument following Lemma~\ref{g:lem:descent}).

\begin{remark}[The first nontrivial rank]
For $r=2$, the distribution has only two nonzero entries.  If $H$
is odd, they are
\[
 (M_1(T),M_2(T))=(Q^2+1,\,Q(Q^2+1)),
\]
whereas for even $H$ they are
\[
 (M_1(T),M_2(T))=((Q+1)^2,\,Q(Q^2-1)).
\]
Both pairs sum to $(Q+1)(Q^2+1)$, the total number of Lagrangians. In odd characteristic, the known $i=1$ count discussed in the geometric context below already determines this entire rank-two distribution; rank three is the first rank in which additional intermediate counts are needed.
Thus the parity phenomenon already affects the distribution in the
smallest rank with a distance strictly between zero and $r$.
\end{remark}

The transverse case $L\cap TL=0$, obtained by setting $i=r$, is
\begin{equation}\label{g:eq:intro-transverse}
 M_r(T)=Q^{\binom r2}
 \bigl(Q^r+(-1)^{(r-1)(H-1)}\bigr).
\end{equation}
The transverse count will also enter the frame-counting discussion
in Section~\ref{g:sec:return}.

\subsection{Comparison with odd orthogonal geometry}\label{bc:sec:intro}
In odd characteristic, we compare the actions of the split
odd orthogonal and symplectic groups on maximal totally singular
and Lagrangian subspaces, respectively.
Theorem~\ref{bc:thm:all} shows that the two distance distributions
agree whenever the strongly regular semisimple Shintani norms
have the same signed Weyl cycle type. This applies at every
extension degree. Corollary~\ref{bc:thm:intro} gives a closed
formula in the linear case for tori of negative single-cycle type.

\subsection{Spectral and probabilistic consequences}
The distance eigenvalues admit a classical $q$-Krawtchouk description \cite{Stanton}; we use the distance recurrence below. The distance relations of a dual polar graph form a commutative
association scheme \cite{BCN,LeeTanaka}. Its eigenspaces decompose
the permutation module on Lagrangians. Under our hypotheses, the
trace of $T$ vanishes on all but two of these eigenspaces; the
nonconstant eigenspace with nonzero trace depends on the parity
of $H$. This gives exact counts of walks from $L$ to $TL$ after
summing over $L$. For odd $H$, the distance of a uniformly chosen
Lagrangian from its image is distributed as one plus a sum of
independent Bernoulli variables. These consequences are proved in
Section~\ref{g:sec:applications}.

\subsection{Normalization within the transverse stratum}
The transverse count \eqref{g:eq:intro-transverse} counts subspaces,
without a choice of basis. Attaching an arbitrary ordered basis to
each such subspace multiplies the count by $|\GL_r(Q)|$. A normalized transverse frame, in contrast,
requires an ordered basis satisfying
\[
 \omega(v_i,Tv_j)=\delta_{ij}.
\]
Transversality alone does not ensure that such a basis exists.

Section~\ref{g:sec:return} gives an intrinsic criterion. For a
transverse Lagrangian $W$, let $p_W$ be projection onto $W$
along $TW$ and put $R_W=-p_W\circ T^2|_W$. If $H$ is even,
a normalized basis exists exactly when $R_W^{H/2}=I$.
If $H$ is odd, the condition is $R_W^H=I$ together with the
requirement that the symmetric form descended to $\F_P$ be
isometric to $I_r$. In odd characteristic this is a determinant
square-class condition; in characteristic two it is nonalternation.
When a normalized basis exists, its number is $|\UU_r(P)|$ or
$|\OO(I_r,P)|$ according as $H$ is even or odd.
The criterion applies to arbitrary invertible semilinear symplectic
maps, without the regular elliptic hypothesis. It identifies the
subset relevant to normalized coefficient counts; the distribution
theorem evaluates the whole transverse stratum.

\subsection{Proof strategy}
Lang descent realizes the displacement counts as twisted fixed
points. The Digne--Michel full-flag formula computes their traces at
the actual Hecke parameter $Q=P^H$. The split type-$C$ Frobenius
phases are signs, so the coefficients depend on $H$ through its
parity. In even degree they are Weyl character values; in odd degree
they are principal-series unipotent character values. We use a single cohook removal for the elliptic case and Lusztig Fourier matrices for the general closed formula. The passage to the Siegel parabolic
uses the common number of complete flags refining a Lagrangian.
The resulting distance-algebra calculation gives each intermediate
intersection count.

\subsection{Geometric context and relation to earlier work}
For the $P$-power Frobenius on the Lagrangian Grassmannian, consider
the locally closed, coarse Deligne--Lusztig strata
\[
 X_i=\{U\in\Lag(r,2r)(\overline k):\dim(U\cap FU)=r-i\}.
\]
Their geometry belongs to the partial-flag framework of
\cite{DL}. The union $X_0\sqcup X_1$ occurs in the Coxeter
stratification studied by Rapoport--Terstiege--Wilson
\cite[\S5]{RTW}. In odd characteristic, Muller
\cite[Proposition~3.1 and Theorem~6.1]{Muller} determines its
graded equivariant cohomology with Frobenius. Under our regular
elliptic hypothesis, these results also recover the $i=1$ count (and hence the entire distribution in rank two, using $M_0=0$ and total mass). Our theorem treats each $X_i$,
for all $0\le i\le r$, and gives explicit twisted fixed-point
counts for arbitrary extension degree $H$ in every characteristic.

He--Li--Zhu \cite[Theorems~2.8.1 and~4.5.4]{HLZ} give character
formulas for closed fine Deligne--Lusztig varieties, including a
symplectic case, with applications to arithmetic intersections; see
also \cite{Wang}. The present problem asks for a distribution over
individual \emph{coarse} strata, retaining the Frobenius power
$F^H$. A related but distinct linear-algebraic problem is the
counting of splitting and anti-invariant subspaces in
\cite{PRsplit,PRanti}: transversality here additionally imposes the
Lagrangian condition, and our theorem includes every possible
intersection dimension. These comparisons clarify the scope of the
complete-distribution statement without requiring any of the
cited counting formulas as an input.

\subsection{Organization}
Section~\ref{g:sec:geometry} states the counting theorem.
Sections~\ref{g:sec:descent}--\ref{g:sec:evaluation} establish
Lang descent, the spherical labels, and the trace evaluations.
Section~\ref{g:sec:distribution} then computes the distribution.
Section~\ref{bc:sec:all} proves the odd orthogonal comparison,
and Section~\ref{g:sec:applications} develops the spectral and
probabilistic consequences. Section~\ref{g:sec:return} treats
normalized transverse frames. The final section describes the
remaining counting problems.

\section{The geometric counting theorem}\label{g:sec:geometry}
Let $(V,\omega)$ be a $2r$-dimensional symplectic space over $K$.
Let $T$ be an invertible $F$-semilinear map satisfying
\[
 \omega(Tv,Tw)=F(\omega(v,w)).
\]
Recall that $k=\F_P$, $K=\F_{P^H}$, $Q=P^H$, and
$F(a)=a^P$. Assume that the characteristic polynomial of the
$K$-linear map $T^H$ is irreducible over $k$; write it as $G\in k[Z]$.
For $i=0,\ldots,r$, put
\[
 M_i(T)=
 \#\{L\in\Lag(V)(K):\dim_K(L\cap TL)=r-i\}.
\]
We use $\gb{a}{b}$ for a Gaussian binomial
coefficient. The main quantities used in the proof are:
\begin{center}
\begin{tabular}{@{}lp{0.68\textwidth}@{}}
\toprule
Notation & Meaning \\
\midrule
$M_i(T)$ & Number of $L$ with $\dim_K(L\cap TL)=r-i$. \\
$X_i$ & Geometric stratum defined by $\dim(U\cap FU)=r-i$. \\
$a$ & Descended regular elliptic element in $\Sp_{2r}(P)$. \\
$A_i$ & Distance-$i$ matrix on the rational Lagrangians. \\
$W_j$ & Distance eigenspace. \\
$\tau_j(H)$ & Trace of the permutation induced by $T$ on $W_j$. \\
\bottomrule
\end{tabular}
\end{center}

\begin{theorem}[Intersection distribution]\label{g:thm:distribution}
We have $M_0(T)=0$. For $1\le i\le r$,
\begin{equation}\label{g:eq:distribution}
 M_i(T)=
 \begin{cases}
 Q^{\binom{i}{2}}\gb{r-1}{i-1}(Q^r+1),&H\text{ odd},\\[2mm]
 Q^{\binom{i}{2}}\gb{r}{i}(Q^i-(-1)^i),&H\text{ even}.
 \end{cases}
\end{equation}
In particular,
\begin{equation}\label{g:eq:transverse}
 \#\{L:L\cap TL=0\}
 =
 Q^{\binom r2}
 \left(Q^r+(-1)^{(r-1)(H-1)}\right).
\end{equation}
\end{theorem}
The distribution depends only on $Q,r$ and the parity of $H$.
The proof occupies Sections~\ref{g:sec:descent}--\ref{g:sec:distribution} and is independent of the general Fourier-block evaluation in Section~\ref{bc:sec:all}.

\section{Lang descent and the fixed-point model}\label{g:sec:descent}
Let $\mathbf G=\Sp_{2r}$ over $k$, let
$\mathcal L=\Lag(r,2r)$, and let $F$ denote their $P$-power
Frobenius. Group elements used in the descent construction lie in
$\mathbf G(\overline k)$; as usual, $\mathbf G^{F^H}=\Sp_{2r}(Q)$.
The locally closed subvariety
\[
 X_i=\{U\in\mathcal L:\dim(U\cap FU)=r-i\}
\]
carries commuting actions of $\mathbf G^F=\Sp_{2r}(P)$ and $F$.
In a standard symplectic basis, write $T=CF$ with
$C\in\mathbf G^{F^H}$.

\begin{lemma}[Descent]\label{g:lem:descent}
Choose $h\in\mathbf G(\overline k)$ such that $C=hF(h)^{-1}$, and put
$a=F^H(h)^{-1}h$. Then $a\in\mathbf G^F$,
$T^H=hah^{-1}$ as a $K$-linear transformation, and
\begin{equation}\label{g:eq:fixed}
 M_i(T)=\#\Fix(a^{-1}F^H\mid X_i).
\end{equation}
The element $a$ is regular semisimple and belongs to a maximal torus
of Coxeter type. Its centralizer in $\mathbf G^F$ has order $P^r+1$.
\end{lemma}
\begin{proof}
Lang's theorem gives $h$.
The identity $F^H(C)=C$ implies $F(a)=a$, and
\[
 C F(C)\cdots F^{H-1}(C)
 =hF^H(h)^{-1}=hah^{-1}.
\]
Writing $L=hU$, we have $TL=hFU$.
Moreover, $F^H(L)=L$ is equivalent to $a^{-1}F^H(U)=U$.
This proves \eqref{g:eq:fixed}.
Since $T^H=hah^{-1}$, the characteristic polynomial of $a$ is $G$.

For a root $\alpha$ of $G$, irreducibility gives a Frobenius orbit of
length $2r$. Self-reciprocity gives $\alpha^{-1}=\alpha^{P^j}$ for
some $0\le j<2r$. The inversion commutes with Frobenius and is an
involution, so $2r\mid 2j$. Moreover $j\ne0$, since a self-inverse
element lies in $k$ and cannot have degree $2r$. Therefore $j=r$.
The $2r$ Frobenius conjugates of $\alpha$ are distinct.
Consequently, $a$ is regular, and its torus has Weyl group type
a negative $r$-cycle, which is the Coxeter type in type $C_r$.
The corresponding finite torus is
$\ker(N_{\F_{P^{2r}}/\F_{P^r}})$, of order $P^r+1$.
\end{proof}

The rational conjugacy class of $a$ is independent of the Lang solution: replacing $h$ by $hb$ with $b\in\mathbf G^F$ replaces $a$ by $b^{-1}ab$. We call this class the Shintani norm in our convention. The characteristic polynomial of $T^H$ is defined over $k$ because $T$ commutes with $T^H$, and it is self-reciprocal because $T^H$ is symplectic. Thus only irreducibility over $k$ is an extra assumption.

Fix a prime $\ell\ne p$ and use compactly supported
$\ell$-adic cohomology with coefficients in $\overline{\Q}_\ell$.
When comparing character values with complex representations, fix
an identification of the relevant roots of unity in the two
coefficient fields. On cohomology, $F$ denotes the pullback $F^*$.
We use the finite-group action $g\mapsto(g^{-1})^*$.
Thus the pullback of the fixed-point map $a^{-1}F^H$
has character argument $a$ in the alternating trace.

The case $i=0$ can already be settled. The points of $X_0$ are
the $k$-rational Lagrangians, so a fixed point of $a^{-1}F^H$ in
$X_0$ would be an $a$-invariant proper nonzero $k$-subspace.
The irreducibility of $G$ excludes this. Hence $M_0(T)=0$,
independently of the later trace calculation.

The trace comparison used below applies first to complete flags
and then to the distance operators by parabolic compression.
Its normalization and the number of refinements are established in Proposition~\ref{g:prop:shintani-trace}. This uses the ordinary
split Frobenius in every defining characteristic.

\section{Dual polar distance operators}\label{g:sec:rigidity}
The variety $\mathcal L$ and its finite set of rational points
$\Omega_Q=\mathcal L(K)$ play different roles. In this section
we work with the complex permutation module
\[
 \C[\Omega_Q]=\bigoplus_{L\in\Omega_Q}\C\cdot[L],
\]
whose basis vectors are indexed by rational Lagrangians.
Both $\Sp_{2r}(Q)$ and $T$ act by permuting its basis.

On $\Omega_Q$, define $d(L,L')=r-\dim_K(L\cap L')$.
Let $A_i$ be the distance-$i$ matrix, with entries
$(A_i)_{L,L'}=1$ if $d(L,L')=i$ and $0$ otherwise; thus $A_0=I$.
The group orbits on ordered pairs of Lagrangians are classified
by distance. Consequently the matrices $A_0,\ldots,A_r$ span
the full commuting algebra
$\End_{\Sp_{2r}(Q)}(\C[\Omega_Q])$.
The dual polar graph is distance-regular, so this algebra is
commutative and generated by $A_1$. Commutativity of the full
commuting algebra implies that the permutation representation
decomposes multiplicity-freely as
\begin{equation}\label{g:eq:decomposition}
 \C[\Omega_Q]=W_0\oplus W_1\oplus\cdots\oplus W_r,
\end{equation}
and the eigenvalue of $A_1$ on $W_j$ is
\begin{equation}\label{g:eq:theta}
 \theta_j(Q)=Q[r-j]_Q-[j]_Q,\qquad
 [m]_Q=1+Q+\cdots+Q^{m-1},
\end{equation}
with $[0]_Q=0$.
The intersection numbers are
\begin{equation}\label{g:eq:intersection}
 b_i=Q^{i+1}[r-i]_Q,\quad
 c_i=[i]_Q,\quad
 a_i=(Q-1)[i]_Q,
\end{equation}
and
\[
 A_1A_i=b_{i-1}A_{i-1}+a_iA_i+c_{i+1}A_{i+1},
\]
where nonexistent endpoint terms are omitted.
These formulas and the eigenvalues \(\theta_j(Q)\) are recorded
in \cite[\S3, (3.1)--(3.2)]{LeeTanaka} for diameter at least
three. In rank one the graph is the complete graph on \(Q+1\)
vertices, with eigenvalues \(Q,-1\). In rank two the valency
is \(Q(Q+1)\): each of the \(Q+1\) lines of a vertex \(L\)
lies in exactly \(Q\) other vertices. For adjacent vertices
\(L,L'\), any common neighbor contains \(L\cap L'\).
Indeed, lines in \(L,L'\) outside the intersection have
nonzero pairing, as is seen in the two-dimensional
symplectic quotient $\ell^\perp/\ell$, where $\ell=L\cap L' $. Thus there are
\(Q-1\) common neighbors. For disjoint \(L,L'\), the pairing
between them is perfect, and each line in \(L\) spans a common
neighbor together with its annihilator line in \(L'\).
There are \(Q+1\) such neighbors. These counts give the
displayed intersection numbers in rank two. On the orthogonal
complement of the constants in the permutation module the
distance recurrence gives
\[
 A_1^2+2A_1-(Q^2-1)I=0,
\]
so the other two eigenvalues are \(Q-1\) and \(-Q-1\), as claimed.

Let $U_T$ be the permutation operator $[L]\mapsto[TL]$.
It commutes with all distance matrices and preserves each $W_j$. Put
\[\tau_j(H)=\Tr(U_T\mid W_j).\]
By symmetry of distance, $\Tr(A_iU_T)=M_i(T)$.
Conversely, let $p_i(j)$ be the scalar by which $A_i$ acts on
$W_j$. Since $T$ preserves each summand, we obtain
\begin{equation}\label{g:eq:distance-trace-decomposition}
 M_i(T)=\Tr(A_iU_T\mid\C[\Omega_Q])
       =\sum_{j=0}^r p_i(j)\tau_j(H).
\end{equation}
Thus there are two inputs to the final count: the distance
matrix eigenvalues $p_i(j)$, determined by the graph, and the
traces $\tau_j(H)$ of the semilinear permutation on its
irreducible summands. The traces are identified directly from the parabolic formula.

\section{Evaluation of the odd and even traces}\label{g:sec:evaluation}
\subsection{Identifying the spherical constituents}
\begin{lemma}[Spherical labels and the adjacency index]
\label{g:lem:spherical-labels}
For every prime power $Q$ and $0\le j\le r$, the eigenspace $W_j(Q)$ with
adjacency eigenvalue $\theta_j(Q)$ is the principal-series
unipotent representation labeled by $((r-j),(j))$.
\end{lemma}
\begin{proof}
Let $\mathsf B$ be the split Borel of $\Sp_{2r}(Q)$ and
$\mathsf P$ its Siegel parabolic. The flag permutation module
has the split type-$C_r$ Hecke algebra as commuting algebra,
with generators $T_0,T_1,\ldots,T_{r-1}$ satisfying
$(T_i-Q)(T_i+1)=0$. Number them so that $T_1,\ldots,T_{r-1}$
generate the type-$A_{r-1}$ Siegel subalgebra. The usual
principal-series correspondence identifies the Lagrangian
permutation module with the parabolic trivial-isotypic part
of this flag module; see \cite{DMbook}.
On specializing to the Weyl groups, the relevant multiplicities
are those in $\operatorname{Ind}_{\mathfrak S_r}^{W(C_r)}1$.
Restriction of a bipartition $(\alpha,\beta)$ to
$\mathfrak S_r$ is induced from $S^\alpha\boxtimes S^\beta$.
It contains the trivial representation exactly when both
$\alpha$ and $\beta$ are rows, and then once.
Hecke deformation therefore gives the list $((r-j),(j))$,
each with a one-dimensional parabolic invariant space.

It remains to identify the adjacency index, rather than just
the list of labels. Let $e_J$ be the trivial idempotent of the
Siegel Hecke subalgebra and define the Jucys--Murphy elements
\[
 \mathcal J_k=Q^{1-k}T_{k-1}\cdots T_1T_0T_1\cdots T_{k-1},
 \quad 1\le k\le r,\qquad
 \mathcal Z=\sum_{k=1}^r\mathcal J_k.
\]
The sum $\mathcal Z$ is central. In the convention with
cyclotomic parameters $(Q,-1)$, its scalar on $(\alpha,\beta)$ is
\[
 \sum_{(a,b)\in\alpha}Q^{b-a+1}
 -\sum_{(a,b)\in\beta}Q^{b-a};
\]
these are the standard content eigenvalues, with the normalization
above; see \cite[\S2.2 and Theorem~3.2]{MathasSurvey}.
The seminormal hypothesis holds over $\mathbb C$: $Q>1$,
the type-$A$ Poincar\'e factors are positive, and all cross
parameter factors have the form $Q^{d+1}+1\ne0$ for integers $d$.

Since $e_JT_i=T_ie_J=Qe_J$ for $i\ge1$,
\[
 e_J\mathcal J_ke_J=Q^{k-1}e_JT_0e_J,\qquad
 e_J\mathcal Ze_J=[r]_Qe_JT_0e_J.
\]
On $\C[\Sp_{2r}(Q)/\mathsf P]$, the operator $[r]_Q e_JT_0e_J$ acts as $A_1$. Indeed, $e_JT_0e_J$ is supported on the
distance-one double coset and has row sum $Q$, whereas
$A_1$ has row sum $Q[r]_Q$; transitivity on distance-one
pairs fixes the scalar. Thus $\mathcal Z$ acts as the
adjacency matrix after parabolic compression.
For $(\alpha,\beta)=((r-j),(j))$, its content scalar is
\[
 Q(1+\cdots+Q^{r-j-1})-(1+\cdots+Q^{j-1})
 =Q[r-j]_Q-[j]_Q=\theta_j(Q),
\]
with empty sums interpreted as zero.
The $\theta_j(Q)$ are distinct, so this identifies each
label with precisely $W_j(Q)$. The argument takes place in a
characteristic-zero Hecke algebra and imposes no bound on the
defining characteristic of the finite group.
\end{proof}

\begin{proposition}[Spherical Shintani trace]\label{g:prop:shintani-trace}
For a split symplectic group over any finite field, or a split odd orthogonal group in odd characteristic, let $T=yF$ on rational flags over $\F_{P^H}$, and let $a=F^H(h)^{-1}h$ with $y=hF(h)^{-1}$. Assume $a$ has connected torus centralizer. On the spherical summand indexed by $((r-j),(j))$, the trace is the Weyl character at the torus class of $a$ for even $H$, and the principal-series unipotent character at $a$ for odd $H$.
\end{proposition}
\begin{proof}
On full flags, writing the flag as $hz$ converts position $w$ into
the fixed points of $a^{-1}F^H$ on the Deligne--Lusztig variety
$X(w)$. The group acts on cohomology by inverse pullback, so the
group element in the alternating trace is $a$. The Asai--Digne--Michel
formula \cite[Theorem~2.4.10 and Remark~2.4.11]{Asai} and \cite[Ch.~III, Corollary~3.5(i)]{DM85}, in the form of
\cite[proof of Theorem~1.6]{Geck}, expands this trace with
Hecke parameter $Q$ and coefficient at $\chi$ given by
\[
 \Gamma_{\chi,H}(a)=\sum_\rho
      \langle R_\chi,\rho\rangle\omega_\rho^H\rho(a).
\]
Here $R_\chi$ is the almost character indexed by $\chi$ and
$\omega_\rho$ is the normalized Frobenius phase. In the split case \(F\) acts trivially on the Weyl group,
and the extension degree in \cite[Ch.~III, Corollary~3.5(i)]{DM85}
is \(H\). The trace identity is applied directly at the
Hecke parameter \(Q=P^H\). In particular, the large-field convention in paragraph (1.1) of \cite{Geck} concerns generic-degree arguments, not the point-count identity used here. We use the actual flag permutation extension, not an arbitrary extension of a principal-series character. The norm convention is fixed by the identity $M_i=\#\Fix(a^{-1}F^H\mid X_i)$, rather than by interchanging Shintani conventions in characteristic two.

We spell out the passage to the Siegel parabolic. Let
\(\mathcal B_Q\) be the set of rational complete flags and
\(\pi_Q:\mathcal B_Q\to\Omega_Q\) the forgetful map to the
rational maximal isotropic subspaces. Put
\(n_J=\sum_{w\in W_J}Q^{\ell(w)}\), the common fiber size.
Write \(T_w\) for the unnormalized relative-position matrix
on \(\mathcal B_Q\), with entry \(1\) for a pair of flags of
relative position \(w\). Pullback \(\pi_Q^*\) acts on functions,
and \(\pi_{Q*}\) sums a function over each fiber. Hence
\(\pi_{Q*}\pi_Q^*=n_J I\). Define
\[
 e_J=\frac{1}{n_J}\sum_{w\in W_J}T_w,\qquad
 D_i=\frac{1}{n_J}\sum_{w\in W_Jw_iW_J}T_w .
\]
For two complete flags, membership of their relative position
in \(W_Jw_iW_J\) is equivalent to their images being at
distance \(i\). Thus the matrix identities are
\[
 e_J=\frac{1}{n_J}\pi_Q^*\pi_{Q*},\qquad
 D_i=\frac{1}{n_J}\pi_Q^* A_i\pi_{Q*}.
\]
In particular \(e_J\) is the fiber-averaging projector,
\(D_i=e_JD_i e_J\), and \(D_i\pi_Q^*=\pi_Q^*A_i\).
The semilinear permutation of flags commutes with \(e_J\) and
induces the given permutation of \(\Omega_Q\). The trace of
\(D_i\) composed with this permutation is therefore \(M_i(T)\).
Equivalently, summing the twisted full-flag counts over the
double coset counts exactly \(n_J\) lifts of each maximal
isotropic subspace contributing to \(M_i(T)\).

On a simple Hecke module, \(D_i\) vanishes on \(\ker e_J\);
its trace is its trace on the parabolic invariant space.
This space has dimension zero outside the spherical
constituents and dimension one on each of them. On the
constituent with label \(((r-j),(j))\) it acts by \(p_i(j)\),
by the above identification with \(A_i\) and
Lemma~\ref{g:lem:spherical-labels}. Substituting the
full-flag trace expansion into the double-coset sum gives
\[
 M_i(T)=\sum_{j=0}^r p_i(j)\,
          \Gamma_{((r-j),(j)),H}(a).
\]

The phases are signs in split types $B,C$
\cite[Proposition~2.4.4]{Asai}; see also \cite{LusztigReductive,Geck}. For even $H$ the coefficient is
$R_\chi(a)=\chi(c)$, where $c$ is the Weyl class of the torus.
For odd $H$ the coefficient equals its value at $H=1$ at the
same base field and norm. At $H=1$, $y=hah^{-1}$, and both $y$ and $a$ are rational. Since $C_{\mathbf G}(a)$ is connected, Lang's theorem permits a rational conjugating element (adjust $h$ by an element of this centralizer). In particular this uses strong regularity. The trace on the flag permutation module is $\sum_\chi\chi_P(T_w)\rho_\chi(a)$. Comparison of the full-flag
trace expansions, using independence of the Hecke irreducible
characters, identifies $\Gamma_{\chi,1}(a)$ with the value at
$a$ of the corresponding principal-series unipotent character.

The type-$B$ spherical labeling and eigenvalues follow from the same equal-parameter Hecke calculation: the Siegel node is the exceptional sign-change node in both signed-permutation Coxeter systems. We use the Tits deformation labeling with the trivial character on the first partition, which is the charged beta-set convention for the principal series in \cite[\S\S1.1.1,1.2.4]{DN}. The distance eigenmatrix is invertible, so comparison with \eqref{g:eq:distance-trace-decomposition} identifies the individual traces with these coefficients (the same distance argument applies in type $B$).
\end{proof}

\subsection{The parity-dependent trace values}
\begin{proposition}\label{g:prop:trace}
For $0\le j\le r$,
\begin{equation}\label{g:eq:traces}
 \tau_j(H)=
 \begin{cases}
 \delta_{j0}-\delta_{j1},&H\text{ odd},\\
 \delta_{j0}-\delta_{jr},&H\text{ even}.
 \end{cases}
\end{equation}
Here $\delta$ is the Kronecker delta. Thus only $W_0,W_1$
contribute to distance traces in odd extension degree, and only
$W_0,W_r$ in even extension degree. When $r=1$ these are the
same two summands in both cases.
\end{proposition}
\begin{proof}
By Proposition~\ref{g:prop:shintani-trace}, for even $H$ the signed-subset realization of the spherical Weyl character gives the coefficients of $1-u^r$. For odd $H$, use the hook/cohook rule of L\"ubeck--Malle \cite[Theorem~3.3]{LM}. The spherical symbol is $\binom{\{0,r-j+1\}}{\{j\}}$ in the principal-series convention (see \cite[\S\S1.1.1,1.2.4]{DN}). A negative $r$-cycle requires removing one $r$-cohook. At $j=0$ the upper entry $r+1$ moves to the lower entry $1$, with sign $+1$; at $j=1$ the upper entry $r$ moves to the lower entry $0$, with sign $-1$. The resulting rank-zero symbols have value one. For $2\le j<r$ no entry is large enough, and for $j=r\ge2$ the lower entry $r$ cannot move to the occupied upper entry $0$. For $r=1$ the same first two removals apply. Thus the odd trace is $\delta_{j0}-\delta_{j1}$ independently of the general Fourier-block calculation.
\end{proof}

\section{Computing the intersection distribution}\label{g:sec:distribution}
We now combine the trace values with the distance eigenvalues.
No further cohomological input is needed in this section.
By \eqref{g:eq:distance-trace-decomposition} and
Proposition~\ref{g:prop:trace}, only $p_i(0),p_i(1)$ contribute
for odd $H$, and only $p_i(0),p_i(r)$ for even $H$.
We first compute these three eigenvalues, then substitute them
into the trace formula.

\subsection{The three required distance eigenvalues}
The eigenvalues of $A_i$ on the indicated summands are
\begin{align}
 p_i(0)&=Q^{i(i+1)/2}\gb ri,\label{g:eq:p0}\\
 p_i(r)&=(-1)^iQ^{\binom i2}\gb ri,\label{g:eq:pr}\\
 p_i(1)&=p_i(0)
 \frac{(Q^r+1)Q^{-i}-2}{Q^r-1}.\label{g:eq:p1}
\end{align}
In particular, $W_0$ is the constant subspace, so $p_i(0)$
is the number of Lagrangians at distance $i$ from any given one.
The denominator $Q^r-1$ is nonzero since $Q>1$.
When $r=1$, the labels $1$ and $r$ coincide, and the last two
formulas give the same eigenvalues.

Here is a verification from the distance recurrence, including
its normalization. Restricting the matrix identity associated
with \eqref{g:eq:intersection} to $W_j$ gives
\begin{equation}\label{g:eq:distance-eigenvalue-recurrence}
 \theta_j p_i(j)
 =b_{i-1}p_{i-1}(j)+a_ip_i(j)+c_{i+1}p_{i+1}(j),
\end{equation}
with nonexistent endpoint terms omitted. The initial values are
$p_0(j)=1$ and $p_1(j)=\theta_j$. Since $c_{i+1}=[i+1]_Q\ne0$,
the recurrence determines the remaining eigenvalues uniquely.

For a more explicit check, put
$v_i=Q^{i(i+1)/2}\gb{r}{i}$.
The Gaussian binomial ratios give
\[
 \frac{v_i}{v_{i-1}}
 =Q^i\frac{[r-i+1]_Q}{[i]_Q}
 \qquad(1\le i\le r).
\]
Writing $p_i(j)=v_if_i$ therefore transforms
\eqref{g:eq:distance-eigenvalue-recurrence} into
\[
 \theta_j f_i
 =[i]_Qf_{i-1}+(Q-1)[i]_Qf_i
       +Q^{i+1}[r-i]_Qf_{i+1}.
\]
The first or last term is omitted at the corresponding endpoint.
The three proposed solutions have
\[
 f_i=1,\qquad
 f_i=(-1)^iQ^{-i},\qquad
 f_i=\frac{(Q^r+1)Q^{-i}-2}{Q^r-1},
\]
respectively. Substitution using
$[r]_Q=[i]_Q+Q^i[r-i]_Q$ gives the eigenvalues
$\theta_0=Q[r]_Q$, $\theta_r=-[r]_Q$, and
$\theta_1=[r]_Q-2$.
Each solution has $p_0=1$ and $p_1=\theta_j$.
Uniqueness proves \eqref{g:eq:p0}--\eqref{g:eq:p1}.

\subsection{Completion of the count}
\begin{proof}[Proof of Theorem~\ref{g:thm:distribution}]
On $W_j$, the operator $A_iU_T$ is $p_i(j)$ times the
restriction of $U_T$. Consequently
\[
 M_i(T)=\Tr(A_iU_T)=\sum_{j=0}^r p_i(j)\tau_j(H).
\]
The values computed in Proposition~\ref{g:prop:trace} reduce
this sum to
\[
 M_i(T)=
 \begin{cases}
 p_i(0)-p_i(1),&H\text{ odd},\\
 p_i(0)-p_i(r),&H\text{ even}.
 \end{cases}
\]
For $i=0$, both differences vanish, giving $M_0(T)=0$.

For odd $H$ and $i\ge1$, factor out $v_i=p_i(0)$ to obtain
\[
\begin{aligned}
 p_i(0)-p_i(1)
 &=v_i\left(1-
       \frac{(Q^r+1)Q^{-i}-2}{Q^r-1}\right)\\
 &=Q^{\binom i2}\gb{r}{i}
       \frac{(Q^i-1)(Q^r+1)}{Q^r-1}\\
 &=Q^{\binom i2}\gb{r-1}{i-1}(Q^r+1).
\end{aligned}
\]
The last step uses the Gaussian binomial identity
\[
 \gb{r}{i}\frac{Q^i-1}{Q^r-1}
 =\gb{r-1}{i-1},
\]
which follows by cancelling factors in the product definition.

For even $H$, the common factor in
\eqref{g:eq:p0} and \eqref{g:eq:pr} gives directly
\[
 p_i(0)-p_i(r)
 =Q^{\binom i2}\gb{r}{i}\bigl(Q^i-(-1)^i\bigr).
\]
These are the two cases of \eqref{g:eq:distribution}.
Finally, setting $i=r$ and using $\gb{r}{r}=1$ yields
\[
 M_r(T)=Q^{\binom r2}
 \begin{cases}
 Q^r+1,&H\text{ odd},\\
 Q^r-(-1)^r,&H\text{ even}.
 \end{cases}
\]
Since $-(-1)^r=(-1)^{r-1}$, this is precisely the unified
transverse formula \eqref{g:eq:transverse}.
\end{proof}

\begin{remark}
The transverse case also has a direct spectral description.
The relation $A_r$ joins Lagrangians with zero intersection and
is called the opposition relation. Its general eigenvalue is
\[
 p_r(j)=(-1)^jQ^{r(r+1)/2-j(r+1-j)};
\]
see \cite[\S2.8]{Brouwer}.
Using only $j=0,1$ for odd $H$, or $j=0,r$ for even $H$,
recovers the same transverse count. The calculation above
additionally determines every intermediate intersection dimension.
\end{remark}

\begin{remark}[Characteristic two and rank one]
The split phase comparison in Theorem~\ref{bc:thm:all} applies
in characteristic two. In rank one the formulas read $M_0=0$
and $M_1=Q+1$ for either parity. The odd orthogonal comparison
in this paper is stated over fields of odd order.
\end{remark}

\subsection{Total mass and small ranks}
Summing Theorem~\ref{g:thm:distribution}
over all distances gives the total number of rational Lagrangian
subspaces, namely $\prod_{j=1}^r(Q^j+1)$. For odd $H$,
\[
 \sum_{i=1}^rQ^{\binom i2}\gb{r-1}{i-1}(Q^r+1)
 =(Q^r+1)\prod_{j=1}^{r-1}(1+Q^j),
\]
by the Gaussian binomial theorem. For even $H$,
\begin{align*}
 \sum_{i=0}^rQ^{\binom i2}\gb ri(Q^i-(-1)^i)
 &=\prod_{j=1}^r(1+Q^j)-\prod_{j=0}^{r-1}(1-Q^j)\\
 &=\prod_{j=1}^r(1+Q^j).
\end{align*}
The first few transverse numbers are
\[
\begin{array}{c|c}
r&M_r(T)\\\hline
1&Q+1\\
2&Q(Q^2+1)\text{ if $H$ is odd};\quad Q(Q^2-1)\text{ if $H$ is even}\\
3&Q^3(Q^3+1).
\end{array}
\]

\section{Strongly regular semisimple norm types and the \texorpdfstring{\(B/C\)}{B/C} comparison}\label{bc:sec:all}
Let \(Q\) denote the size of the field on which the flags are
defined. Write \(G_C=\Sp_{2r}(Q)\) and, for odd \(Q\),
\(G_B=\SO_{2r+1}(Q)\) in split type. Their respective vertex sets
\(X_C,X_B\) consist of the Lagrangians and the maximal totally
singular subspaces. For an action on \(X_\bullet\), write
\[
 M_i^\bullet(T)=\#\{L\in X_\bullet:\dim(L\cap TL)=r-i\}.
\]

\subsection{The spherical module and its distance label}
Write $G$ for either $G_B$ or $G_C$, and $\mathsf P\subset G$ for the
stabilizer of a maximal totally singular or isotropic $r$-space.
Write $W_j^\bullet$ for the adjacency eigenspace with index $j$;
thus $W_j^\bullet$ is the image of the corresponding distance projector.
Let $W=C_2\wr\mathfrak S_r$ be the common Weyl group and let
$W_J\simeq\mathfrak S_r$ correspond to $\mathsf P$.  We use the standard
principal-series identification between the constituents of
$\Ind_{\mathsf P}^G\mathbf1$ and the constituents of the $W$-module
$\Ind_{W_J}^{W}\mathbf1$ under Tits deformation
\cite[\S\S1--2]{CIK}.
On $W/W_J\simeq\{\pm1\}^r$, the Fourier characters
$\eta_S(x)=\prod_{a\in S}x_a$ give
\begin{equation}\label{bc:eq:wreath}
 \Ind_{W_J}^W\mathbf1=\bigoplus_{j=0}^r
       \varphi_{((r-j),(j))},
\end{equation}
where the $j$-th summand is the span of $\eta_S$ with $|S|=j$.
It is irreducible and has degree ${r\choose j}$.

For completeness, we fix the normalization needed to identify $j$
with the distance-eigenspace label.  Let $\mathcal B\subset\mathsf P$ be a
Borel subgroup, and let $T_w$ be the standard basis of the
Iwahori--Hecke algebra, normalized by
\[
 T_w=|\mathcal B|^{-1}\sum_{x\in\mathcal B\dot w\mathcal B}x,
 \qquad (T_s-Q)(T_s+1)=0.
\]
Write $\pi_J(Q)=\sum_{u\in W_J}Q^{\ell(u)}$; the averaging
idempotent of $\mathsf P$ is
$e_J=\pi_J(Q)^{-1}\sum_{u\in W_J}T_u$.
If $s_0$ is the omitted simple reflection, the distance-one
operator on $\C[G/\mathsf P]$ is the following element of the spherical
Hecke algebra:
\begin{equation}\label{bc:eq:adj}
 \mathsf A_1(Q)=\frac1{\pi_J(Q)}
              \sum_{w\in W_Js_0W_J}T_w.
\end{equation}
Indeed, the displayed operator is the normalized sum over
$\mathsf P\dot s_0\mathsf P$,
so every neighboring coset occurs with coefficient one.
At $Q=1$,~\eqref{bc:eq:adj} becomes the ordinary adjacency
operator of the $r$-cube, acting on the Fourier component of
degree $j$ by $r-2j$.

The dual polar graphs for the two geometries have parameter $e=1$
and the same adjacency eigenvalues
\begin{equation}\label{bc:eq:eig}
 \theta_j(Q)=Q[r-j]_Q-[j]_Q,\qquad
 [a]_Q=(Q^a-1)/(Q-1),\quad 0\le j\le r,
\end{equation}
see~\cite{BCN,LeeTanaka}. The two split groups have the same
Hecke algebra with parameter $Q$ and the same Siegel subalgebra.
The Jucys--Murphy calculation in
Lemma~\ref{g:lem:spherical-labels} therefore applies to both:
the spherical adjacency operator has scalar $\theta_j(Q)$ on
$((r-j),(j))$. Thus this bipartition labels precisely
$W_j^\bullet$. The specialization $\theta_j(1)=r-2j$ agrees
with the hypercube labeling above: the sum over the $r$ single
coordinate flips multiplies the function $\eta_S$ by
$(r-|S|)-|S|$. This check is at the group-algebra specialization
and is independent of the phase calculation.

\subsection{Lusztig symbols and the semilinear trace formula}
The defect-one principal-series symbol attached to
$((r-j),(j))$ is
\begin{equation}\label{bc:eq:symbol}
 \mathcal S_j=\begin{pmatrix}0&r-j+1\\j\end{pmatrix},
 \qquad 0\le j\le r.
\end{equation}
Here the top and bottom entries denote finite sets (not ordered
rows).  In the charged beta-set convention of~\cite[\S\S1.1.1,
1.2.4]{DN}, the principal series has charge $(0,-1)$;
choosing two beads for the first partition and one for the second
transforms $((r-j),(j))$ into the displayed symbol.
In particular it has rank $r$ and defect one.

Let \(F\) be the \(P\)-power Frobenius of the split algebraic
group \(\mathbf G\) underlying the chosen geometry, and take
\(Q=P^H\), so \(G=\mathbf G^{F^H}\).
Write \(T=yF\), choose \(h\in\mathbf G(\overline{\F}_P)\) with
\(y=hF(h)^{-1}\), and set \(a=F^H(h)^{-1}h\in\mathbf G^F\).
Assume that $a$ is strongly regular semisimple, meaning that its
algebraic centralizer is a maximal torus. Let
$(\ell_\nu,\varepsilon_\nu)_\nu$ be its signed Weyl cycle type.
Define the two integer polynomials
\[
 X(u)=\prod_\nu(1+\varepsilon_\nu u^{\ell_\nu}),\qquad
 Y(u)=\prod_\nu(1+u^{\ell_\nu}),\qquad x_j=[u^j]X(u).
\]
For $1\le j<j'=r+1-j$ put $z_j=[u^j](1-u)Y(u)$.

\begin{theorem}[Full distribution at a strongly regular norm]
\label{bc:thm:all}
For the symplectic setting let $P$ be any prime power; for the split odd orthogonal setting assume $P$ odd. Let $T=yF$ act on the corresponding maximal isotropic subspaces, with strongly regular norm $a$ as defined above. Then the distance-$i$ count is
\[
 M_i(T)=\sum_{j=0}^r p_i(j)\gamma_j .
\]
For even $H$ one has $\gamma_j=x_j$ for all $j$. For odd $H$,
one has $\gamma_0=1$ and, for each $1\le j<j'=r+1-j$,
\[
 \gamma_j=\frac{x_j+x_{j'}+z_j}{2},
 \qquad
 \gamma_{j'}=\frac{x_j+x_{j'}-z_j}{2}.
\]
If $r$ is odd, the remaining index $j=(r+1)/2$ has coefficient $\gamma_j=x_j$.
Here $p_i(j)$ are the common dual polar distance eigenvalues,
computed by the recurrence of Section~\ref{g:sec:distribution}.
In particular, a symplectic and an odd orthogonal semilinear action
with matching strongly regular norm types have the same complete
distance distribution at every extension degree.
\end{theorem}

\begin{proof}
Apply Proposition~\ref{g:prop:shintani-trace} to the strongly regular norm $a$. In even degree the spherical coefficient is the Weyl character value at the torus class $c$; in odd degree it is the corresponding principal-series unipotent value at $a$.

For a unipotent character $\rho$, the regular semisimple Deligne--Lusztig value formula gives $\rho(a)=\langle\rho,R_{\mathsf S}^{\mathbf G}(1)\rangle$, where $\mathsf S=C_{\mathbf G}(a)$; nontrivial torus characters belong to other rational series. Expanding the uniform character $R_{\mathsf S}^{\mathbf G}(1)$ in the almost-character basis gives $\rho(a)=\sum_\psi\psi(c)\langle\rho,R_\psi\rangle$, in the real character conventions of types $B,C$.

The signed-subset model of the Weyl representation
$((r-j),(j))$ gives $\chi(c)=x_j$: a fixed $j$-subset is a union
of cycles, and each cycle in the subset contributes its sign.
For the odd case, for $1\le j<j'=r+1-j$, the symbols \eqref{bc:eq:symbol} at $j$ and $j'$ have the same three single entries $0,j,j'$. There are three defect-one slots in this family; the fourth member has defect three and is not in the principal series. Their rows are
\[
 \binom{\{0,j'\}}{\{j\}},\qquad
 \binom{\{0,j\}}{\{j'\}},\qquad
 \binom{\{j,j'\}}{\{0\}}.
\]
The first is interlacing and therefore special. The third
corresponds to $((j'-1,j),\varnothing)$. Its Weyl value is $z_j$,
because the two-row character is the difference of the
permutation characters on $j$- and $(j-1)$-subsets of the
underlying unsigned permutation. In the above ordering the
principal block of the Fourier matrix for this three-single
family is
\[
 \frac12\begin{pmatrix}1&1&1\\1&1&-1\\1&-1&1\end{pmatrix}.
\]
Indeed the family group is $C_2$, the special pair is the
trivial pair, and the two other principal pairs are the
nontrivial character of the identity and the trivial character
of the nonidentity element, in either order. The normalized
pairing gives the displayed block \cite{LusztigReductive,Geck}.
Multiplying by $(x_j,x_{j'},z_j)^{\mathsf T}$ gives the
two claimed spherical coefficients. The symbol at $j=0$
has one single entry, as does the middle symbol when $j=j'$.
These singleton families leave the corresponding values unchanged.

The split odd orthogonal and symplectic groups have the same
odd-defect symbols, principal-series labels and Fourier matrices
\cite{DN,LusztigReductive}. Together with the common distance
eigenvalues, this proves the semilinear comparison.
\end{proof}

For a single negative $r$-cycle, $X(u)=1-u^r$ and
$Y(u)=1+u^r$. Thus the even trace vector is supported at $0,r$
with values $1,-1$, and the odd trace vector is supported at
$0,1$ with the same values. The rank-one case gives $1,-1$
in both parities. This recovers Proposition~\ref{g:prop:trace}
and the complete distribution in Theorem~\ref{g:thm:distribution},
including the odd orthogonal formulas at every extension degree.

For example, at rank three with two negative cycles of lengths
one and two, the even coefficient vector is $(1,-1,-1,1)$
and the odd one is $(1,0,-1,0)$. The same spherical eigenmatrix
therefore produces different distributions in the two parities.

\begin{corollary}[Linear odd orthogonal comparison]\label{bc:thm:intro}
Let \(r\ge2\) and \(Q\) be odd. Choose regular semisimple
elements \(g_B\in G_B\) and \(g_C\in G_C\), each in a rational
torus of negative single-cycle type. Then
\[
 M_0^B(g_B)=M_0^C(g_C)=0,\qquad
 M_i^B(g_B)=M_i^C(g_C)
 =(Q^r+1)Q^{\binom i2}\gb{r-1}{i-1}
 \quad(1\le i\le r).
\]
The common distance enumerator is
\((Q^r+1)z\prod_{a=1}^{r-1}(1+Q^az)\).
\end{corollary}
\begin{proof}
In torus coordinates a single negative cycle can be written
as \(t,t^Q,\ldots,t^{Q^{r-1}}\), with \(t^{Q^r}=t^{-1}\).
If one coordinate is \(1\) or \(-1\), all coordinates are
equal, and a root of the form \(e_i-e_j\) takes value \(1\)
since \(r\ge2\). Regularity rules this out. The root values
also exclude repetitions between distinct coordinates or
between a coordinate and the inverse of another. In the
natural representation all reciprocal eigenvalue pairs
therefore consist of distinct eigenvalues, with the single
additional eigenvalue \(1\) in type \(B\). The centralizer
in each group is the torus scaling the paired eigenlines by
reciprocal scalars. In type \(B\) the determinant-one condition
fixes the action on the additional line. Thus both elements
are strongly regular semisimple. Apply Theorem~\ref{bc:thm:all}
with \(H=1\) and the negative single cycle. The resulting
difference \(p_i(0)-p_i(1)\) gives the displayed formula by
\eqref{g:eq:p0} and \eqref{g:eq:p1}. The Gaussian binomial
theorem gives the enumerator.
\end{proof}

\section{Consequences for the symplectic dual polar graph}
\label{g:sec:applications}
Assume the hypotheses of Theorem~\ref{g:thm:distribution}.
Write \(X=\Lag(V)(K)\), let \(U_T[L]=[TL]\) on \(\C[X]\),
and use the adjacency eigenvalues
\(\theta_j=Q[r-j]_Q-[j]_Q\) of Section~\ref{g:sec:rigidity}.

\begin{corollary}[Twisted walks]\label{g:cor:walks}
The total number of walks of length \(m\ge0\) from \(L\) to
\(TL\), summed over \(L\in X\), is
\begin{equation}\label{g:eq:walk-count}
 \sum_{L\in X}(A_1^m)_{L,TL}
 =
 \begin{cases}
 (Q[r]_Q)^m-(Q[r-1]_Q-1)^m,&H\text{ odd},\\
 (Q[r]_Q)^m-(-[r]_Q)^m,&H\text{ even}.
 \end{cases}
\end{equation}
Powers with exponent zero are interpreted as one.
\end{corollary}
\begin{proof}
The sum is \(\Tr(A_1^mU_T)\). On \(W_j\) the adjacency
power acts by \(\theta_j^m\), so
Proposition~\ref{g:prop:trace} gives the stated difference.
\end{proof}

\begin{corollary}[Odd-degree Bernoulli decomposition]\label{g:cor:bernoulli}
Suppose \(H\) is odd. For a uniformly chosen \(L\in X\),
the distance \(D_T=d(L,TL)\) has the law of
\(1+\sum_{j=1}^{r-1}B_j\), where the \(B_j\) are independent
and \(\Pr(B_j=1)=Q^j/(1+Q^j)\). In particular,
\[
 \mathbb E[D_T]=1+\sum_{j=1}^{r-1}\frac{Q^j}{1+Q^j},
 \qquad
 \operatorname{Var}(D_T)=\sum_{j=1}^{r-1}\frac{Q^j}{(1+Q^j)^2}.
\]
\end{corollary}
\begin{proof}
The Gaussian binomial theorem applied to
Theorem~\ref{g:thm:distribution} gives
\[
 \mathbb E[z^{D_T}]
 =\frac{\sum_i M_i(T)z^i}{\prod_{j=1}^r(1+Q^j)}
 = z\prod_{j=1}^{r-1}\frac{1+Q^jz}{1+Q^j}.
\]
This is the generating function of the stated sum. Its mean
and variance follow by independence.
\end{proof}

We now turn to the transverse stratum and determine which
of its Lagrangians admit a normalized basis.

\section{Return maps and normalized transverse frames}\label{g:sec:return}
Under the irreducibility hypothesis of
Theorem~\ref{g:thm:distribution}, the transverse count $M_r(T)$
counts all Lagrangians $W$ with $V=W\oplus TW$.
For the normalized coefficient family, we need those transverse
Lagrangians that admit an ordered basis $(v_1,\ldots,v_r)$
satisfying $\omega(v_i,Tv_j)=\delta_{ij}$.
We characterize the existence of such a basis in terms of a
semilinear return map on $W$ and a form on its fixed space.
Throughout this section, $T$ is any invertible $F$-semilinear
symplectic map, with no assumption on the characteristic
polynomial of $T^H$.
\subsection{The return map and the normalization criterion}
Let $W$ be Lagrangian with $V=W\oplus TW$, and let $p_W$ be the
projection onto $W$ along $TW$. Define
\[
 R_W=-p_W\circ T^2|_W,\qquad m=H/\gcd(H,2).
\]
The map $R_W$ is $F^2$-semilinear, and $m$ is the order of
$F^2$ on $K$. All powers of $R_W$ below denote compositions of
semilinear maps. An ordered $K$-basis
$\boldsymbol v=(v_1,\ldots,v_r)$ of $W$ is called normalized if
$\omega(v_i,Tv_j)=\delta_{ij}$. Thus $(\boldsymbol v,T\boldsymbol v)$
is a symplectic basis with its second half prescribed by its first.

\begin{proposition}[Normalization criterion]\label{g:prop:return}
The return map $R_W$ is invertible. A normalized basis exists
if and only if the condition in the applicable case below holds:
\begin{enumerate}
\item If $H$ is even, $R_W^{H/2}=I$.
\item If $H$ is odd and $P$ is odd, $R_W^H=I$ and
$\det K_W$ is a square in $K$, where
$K_W=(\omega(v_i,Tv_j))$ for any $K$-basis of $W$.
\item If $H$ is odd and $P$ is even, $R_W^H=I$ and
there is $u\in W$ with $R_Wu=u$ and $\omega(u,Tu)\ne0$.
\end{enumerate}
When a normalized basis exists, the number of such bases is
$|\UU_r(P)|$ for even $H$, and $|\OO(I_r,P)|$ for odd $H$.
Here $\UU_r(P)=\{S\in\GL_r(\F_{P^2}):
S^{\mathsf T}F(S)=I_r\}$, and
$\OO(I_r,P)=\{S\in\GL_r(P):S^{\mathsf T}S=I_r\}$,
including in characteristic two.
\end{proposition}
\begin{proof}
The pairing between $W$ and $TW$ is nondegenerate, so $K_W$ is
invertible. Write
$T^2\boldsymbol v=\boldsymbol v B+T\boldsymbol v C$.
The $(i,j)$ entry of the pairing
$\omega(T\boldsymbol v,T^2\boldsymbol v)$ is
$F(\omega(v_i,Tv_j))$. Since $TW$ is isotropic, this gives
$-K_W^{\mathsf T}B=F(K_W)$. In these coordinates,
\begin{equation}\label{g:eq:return-coordinate}
 R_W(x)=D_WF^2(x),\qquad D_W=K_W^{-\mathsf T}F(K_W).
\end{equation}
This proves invertibility. A change of basis $\boldsymbol v\mapsto
\boldsymbol v S$ gives
\[
 K_W\mapsto S^{\mathsf T}K_WF(S),\qquad
 D_W\mapsto S^{-1}D_WF^2(S).
\]
A normalized basis makes $D_W=I_r$, and therefore $R_W^m=I$.
In coordinates, this condition is
\[
 D_WF^2(D_W)\cdots F^{2(m-1)}(D_W)=I_r.
\]
Conversely, assume $R_W^m=I$. Put $k_2=K^{F^2}$.
Finite-field semilinear descent identifies
$K\otimes_{k_2}W^{R_W}$ with $W$: the semilinear map $R_W$
defines an action of $\operatorname{Gal}(K/k_2)$ because its
$m$th power is the identity. A $k_2$-basis of $W^{R_W}$ is
therefore a $K$-basis of $W$ in which $D_W=I_r$.
The restriction
$b(u,v)=\omega(u,Tv)$ to $W^{R_W}$ has, in this basis,
a mixed Gram matrix $K_0$ satisfying
\[
 F(K_0)=K_0^{\mathsf T},\qquad F^2(K_0)=K_0.
\]
If $H$ is even, then $k_2=\F_{P^2}$ and $K_0$ is a
nondegenerate Hermitian form over $\F_{P^2}/\F_P$.
Such a form is isometric to $I_r$, yielding a normalized basis.
If $H$ is odd, then $k_2=k$ and $K_0$ is a nondegenerate
symmetric bilinear form over $k$. In odd characteristic it is
isometric to $I_r$ precisely when its determinant is a square.
The determinant changes by $\det(S)^{P+1}$ under the original
basis change, which is a square when $P$ is odd; moreover an
odd-degree field extension preserves square classes of elements of
$k$. This gives the determinant criterion in the statement.
In characteristic two a nondegenerate symmetric bilinear form over
a finite field is isometric to $I_r$ precisely when it is
nonalternating. For completeness, split off a nonsingular line,
and continue so long as the orthogonal complement is
nonalternating. All nonsingular lines can be scaled to have norm
one over the finite field. If a nonzero alternating summand
remains, split it into hyperbolic pairs. A norm-one line with
basis $e$, orthogonal to a hyperbolic pair $u,v$ with pairing
one, has an orthonormal basis together with that pair, namely
$e+u,e+v,e+u+v$. Applying this to each pair gives an orthonormal
basis for the whole form. On $W^{R_W}$ the descended form is
$b(u,v)=\omega(u,Tv)$, so nonalternation is exactly condition (3).

Finally, changes between two normalized bases satisfy
$S^{\mathsf T}F(S)=I_r$. This identity implies $F^2(S)=S$.
For even $H$ these are precisely the unitary matrices over
$\F_{P^2}/k$, and for odd $H$ they are precisely the matrices
in $\OO(I_r,P)$. Their actions on normalized bases are simply
transitive, proving the asserted counts.
\end{proof}

\subsection{Frame counts and coefficient families}
Let $\mathcal N(T)$ denote the set of transverse Lagrangians
satisfying the applicable conditions of
Proposition~\ref{g:prop:return}, and let $\mathcal F(T)$ be the
set of normalized ordered frames. Forgetting the basis gives
\begin{equation}\label{g:eq:normalized-frame-count}
 |\mathcal F(T)|=
 \begin{cases}
 |\UU_r(P)|\,|\mathcal N(T)|,&H\text{ even},\\
 |\OO(I_r,P)|\,|\mathcal N(T)|,&H\text{ odd}.
 \end{cases}
\end{equation}
This should be compared with the unrestricted frame count
$|\GL_r(Q)|M_r(T)$. Theorem~\ref{g:thm:distribution}
evaluates the entire transverse stratum, but does not evaluate
$|\mathcal N(T)|$ in general.

To see the coefficient interpretation, choose a normalized frame.
In the resulting symplectic basis, the semilinear map has the form
\[
 T=\begin{pmatrix}0&-I_r\\ I_r&-A\end{pmatrix}F,
 \qquad A=A^{\mathsf T}.
\]
Indeed, its first block column is prescribed by $T\boldsymbol v$,
its upper right block is $-I_r$ by
\eqref{g:eq:return-coordinate}, and the symplectic condition
makes the remaining block symmetric. Under the regular elliptic
hypothesis of the main theorem, two normalized frames give the same matrix $A$ exactly when the unique change of symplectic basis between $(\boldsymbol v,T\boldsymbol v)$ and $(\boldsymbol v',T\boldsymbol v')$ commutes with $T$. This semilinear centralizer acts freely on frames. Conjugation by $h$ identifies it with $C_{\mathbf G^F}(a)$: commuting with $T$ becomes commuting with $F$, and rationality over $K$ becomes commuting with $a$. Its order is $P^r+1$ by Lemma~\ref{g:lem:descent}. Thus $|\mathcal F(T)|/(P^r+1)$ counts symmetric matrices $A$ whose displayed block matrix defines a semilinear map conjugate to $T$ under the symplectic group. The intersection distribution alone does not determine this quotient.

\section{Further questions}
One remaining problem is to count the subset $\mathcal N(T)$
of transverse Lagrangians singled out by
Proposition~\ref{g:prop:return}. The existence criterion is complete,
but the intersection formula does not evaluate $|\mathcal N(T)|$. For even $H$ one must impose
$R_W^{H/2}=I$; for odd $H$ one must impose $R_W^H=I$ and require
the descended symmetric form to have the prescribed type. A general evaluation would give the
number of symmetric matrices in the block form above through
\eqref{g:eq:normalized-frame-count} and the centralizer quotient.

Finally, one may ask for the joint displacement statistics of
$L,TL,T^2L,\ldots$. These could distinguish orbits having the same
one-step law.

\section*{Statements and Declarations}
\noindent\textbf{Competing interests.}
The authors declare no competing interests.

\medskip
\noindent\textbf{Data availability.}
No external datasets were used. Supplementary computational checks
were not required for the mathematical proofs.

\medskip
\noindent\textbf{AI Declaration.}
The authors used ChatGPT and OpenAI Codex
to assist with exploring proof
strategies, developing proof arguments, formulating conjectures,
writing code for computational checks, checking bibliographic
information, and drafting and revising the manuscript.
The extent of this assistance included mathematical development and
computational work, as well as language and presentation.
The authors are responsible for independently checking and approving
all AI-assisted mathematical arguments, computations, references,
and the final manuscript before submission.

\end{document}